\documentclass[12pt]{article}
\usepackage{amssymb,mathrsfs,amsfonts,graphicx,latexsym,amsmath,amsthm,color}
\usepackage[hidelinks,hyperfootnotes=false,pdfauthor={},pdftitle={Isoperimetric Inequalities for Two Mixed Boundary Value Problems on Triangles}]{hyperref}
\newtheorem{theorem}{Theorem}[section]
\newtheorem{corollary}[theorem]{Corollary}
\newtheorem{remark}[theorem]{Remark}
\definecolor{Dedge}{rgb}{0.69,0.11,0.12}
\numberwithin{equation}{section}
\newcommand{\lDN}{\lambda_1^{LM}}

\newcommand{\dA}{\,\mathrm dA}
\newcommand{\Szego}{Szeg\H{o}}

\newif\ifanonymous
\anonymoustrue

\begin{document}
\setcounter{page}{1}
\title{Spectral isoperimetric inequalities for mixed eigenvalues of the Laplacian on triangles}
\author{Ruifeng Chen}

\date{}
\protect \footnotetext{\!\!\!\!\!\!\!\!\!\!\!\!{
} }
\maketitle ~~~\\[-15mm]

\begin{center}
{\footnotesize School of Mathematics and Physics,\\
Henan University of Urban Construction, Pingdingshan 467036, China\\
Emails: crf@huuc.edu.cn
 }
\end{center}

\begin{abstract}
In this paper, we investigate spectral isoperimetric inequalities for the first mixed eigenvalue of the Laplacian on triangles of prescribed area.
When the Neumann condition is imposed on a shortest side alone, the equilateral triangle uniquely minimizes the first eigenvalue.
When the Dirichlet condition is imposed on just one side, the equilateral triangle is the unique maximizer if that side is shortest and the unique minimizer if it is longest.
Let $c$ denote the length of a shortest side.
When only the side of intermediate length carries the Dirichlet condition, $c^2\lambda_1^M$ has infimum $\pi^2/4$ and attains its supremum precisely on equilateral triangles.
\end{abstract}

\section{Introduction}\label{sec:introduction}
Spectral isoperimetric problems for the Laplacian play a central role in spectral geometry. Among
all bounded domains in $\mathbb{R}^n$ of prescribed volume, which one minimizes the first
Dirichlet eigenvalue? In \emph{The Theory of Sound}, Rayleigh conjectured that the ball is the
minimizer. Faber\cite{Faber} and Krahn\cite{Krahn} subsequently proved this conjecture independently. The classical
Rayleigh--Faber--Krahn theorem places no restriction on the shape of the domain. It is also of
considerable interest to ask the same question under geometric constraints. For instance, if the
admissible domains are the planar $n$-gons of prescribed area, where $n\ge 3$, the disk no longer
belongs to the admissible class. For $n=3$ and $n=4$, P\'olya and \Szego{}~\cite{PolyaSzego} used
Steiner symmetrization to show that the equilateral triangle and the square minimize the first
Dirichlet eigenvalue among triangles and quadrilaterals of prescribed area, respectively. For
$n\ge 5$, however, Steiner symmetrization generally increases the number of sides, and the
argument of P\'olya and \Szego{} breaks down. The spectral isoperimetric problem for $n\ge 5$ thus
presents a particularly appealing challenge. Recently, Wang~\cite{Wang2026} and Li~\cite{Li2026}
have each proposed a proof of the conjecture.

Another natural spectral problem on planar triangles arises when we impose the Dirichlet condition
on some sides and the Neumann condition on the others. The resulting mixed boundary value problem
for the Laplacian is also known as the Zaremba problem~\cite{Zaremba}. Such problems may exhibit
pronounced singularities, particularly when the boundary condition changes from Dirichlet to
Neumann at an interior point of a side of a polygon (see, for example, \cite{PolyaSzego}). In the
problems considered here, the boundary condition changes only at vertices of the triangle, so this
particular difficulty does not arise. We now give a precise formulation.

Let $T$ be a planar triangle with sides $S,M,L$ listed in nondecreasing order of length. For
$\emptyset\ne\mathcal{D}\subset\{L,S,M\}$, consider the eigenvalue problem
\begin{equation}\label{eq:problem-eigen}
 \begin{cases}
 -\Delta u=\lambda^{\mathcal{D}}u,&\text{in }T,\\
 u=0,&\text{on }\mathcal{D},\\
 \dfrac{\partial u}{\partial\vec{\nu}}=0,&\text{on }\partial T\setminus\mathcal{D},
 \end{cases}
\end{equation}
where $\mathcal{D}$ may consist of any combination of sides, $\vec{\nu}$ is the outward unit
normal, and $\partial T$ denotes the boundary of $T$. The spectrum of \eqref{eq:problem-eigen} is
purely discrete. Its eigenvalues can be arranged in nondecreasing order as
\[
 0<\lambda_1^{\mathcal{D}}(T)<\lambda_2^{\mathcal{D}}(T)
 \le\lambda_3^{\mathcal{D}}(T)\le\cdots\nearrow+\infty .
\]
Here $\lambda_i^{\mathcal{D}}$ denotes the $i$th eigenvalue with the Dirichlet condition imposed
on $\mathcal{D}$. For instance, $\lambda_1^{LS}(T)$ denotes the first mixed eigenvalue when the
longest and shortest sides carry the Dirichlet condition and the intermediate side carries the
Neumann condition. When all three sides carry the Dirichlet condition, we write
$\lambda_1(T)=\lambda_1^{LMS}(T)$. The variational principle gives
\[
 \lambda_1^{\mathcal{D}}(T)=\inf_{\substack{u\in W^{1,2}(T)\\u=0\ \text{on }\mathcal{D}}}
 \frac{\int_T|\nabla u|^2\dA}{\int_Tu^2\dA},
\]
where $W^{1,2}(T)$ is the Sobolev space.

For a fixed triangle $T$, if $\mathcal D\subseteq\mathcal D'$, the variational principle
immediately gives
\[
 \lambda_1^{\mathcal D}(T)\le\lambda_1^{\mathcal D'}(T).
\]
How do the first mixed eigenvalues compare when neither of the sets $\mathcal D$ and $\mathcal D'$
contains the other? Siudeja~\cite[Theorem~1.1]{Siudeja} proved that if the three side lengths are
distinct, then
\[
 \lambda_1^{MS}<\lambda_1^{LS}<\lambda_1^{LM}.
\]
For such triangles, Siudeja also conjectured in \cite[Conjecture~1.2]{Siudeja} that
\[
 \lambda_1^S< \lambda_1^M<\lambda_1^L<\lambda_1^{MS}.
\]
Aldeghi and Rohleder~\cite[Corollary~3.2]{Aldeghi} proved that $\lambda_1^L<\lambda_1^{MS}$. Chen,
Gui and Yao~\cite[Theorem~1.4 and Section~4.1]{CGY} subsequently settled the ordering problem in
full. Taking symmetry into account when two sides have the same length, we obtain, for every
triangle $T$,
\begin{equation}\label{eq:order}
 \lambda_1^{S}\le\lambda_1^{M}\le\lambda_1^{L}<
 \lambda_1^{MS}\le\lambda_1^{LS}\le\lambda_1^{LM}<\lambda_1(T).
\end{equation}
Among the first three terms, two consecutive terms are equal if and only if the corresponding
Dirichlet sides have the same length. Among the fourth, fifth and sixth terms, two consecutive
terms are equal if and only if the corresponding Neumann sides have the same length.

The ordering in \eqref{eq:order} compares different mixed boundary conditions on the same
triangle. It is natural to ask which triangles of prescribed area maximize or minimize the first
eigenvalue for a fixed choice of boundary conditions. Let $\mathcal T_A$ be the class of all
planar triangles of area $A>0$. We seek to determine
\[
 \inf_{T\in\mathcal T_A}\lambda_1^{\mathcal D}(T),\qquad \sup_{T\in\mathcal T_A}\lambda_1^{\mathcal D}(T),
\]
and to decide whether these extrema are attained. We call a domain attaining either extremum an
optimal domain for the corresponding variational problem. Throughout the paper we identify
congruent triangles.

For $\lambda_1^{MS}$, Laugesen and Siudeja~\cite[Theorem~6.11]{LaugesenSiudeja} showed that the
right isosceles triangle minimizes the first eigenvalue at fixed area. More precisely, they proved
the following result.
\begin{theorem}[\cite{LaugesenSiudeja}]\label{thm:LS}
Let $T'$ be the right isosceles triangle of area $|T|$. Then
\[\lambda_1^{MS}(T)\ge \lambda_1^{MS}(T'),\]
with equality if and only if $T=T'$.
\end{theorem}
In view of \eqref{eq:order}, we obtain the following consequence.
\begin{corollary}[\cite{LaugesenSiudeja}]
Among all triangles of prescribed area with two Dirichlet sides and one Neumann side, the first
mixed eigenvalue is minimized by the right isosceles triangle with the Neumann condition on its
longest side. In other words,
\[
 \lambda_1^{LM}(T)\ge\lambda_1^{LS}(T)\ge\lambda_1^{MS}(T)\ge
\lambda_1^{MS}(T').
\]
\end{corollary}
If we further require the Neumann condition to be imposed on a shortest side, so that we consider
only $\lambda_1^{LM}(T)$, the right isosceles triangle ceases to be optimal because
$\lambda_1^{SM}$ and $\lambda_1^{LM}$ correspond to different boundary conditions. One of our main
aims is therefore to determine the shape of an optimal domain for $\lambda_1^{LM}$ and to
establish spectral isoperimetric inequalities for several mixed boundary value problems on
triangles. Our results are as follows.

\begin{theorem}\label{thm:main}
Let $T$ be a planar triangle and let $\hat T$ be the equilateral triangle of area $|T|$. Then
\begin{equation}\label{eq:main}
 \lDN(T)\ge \lDN(\hat{T}),
\end{equation}
with equality if and only if $T\cong\hat T$.
\end{theorem}
For the mixed eigenvalue problems corresponding to \(\lambda_1^S\) and \(\lambda_1^L\), we establish the following spectral isoperimetric inequalities. We point out that the lower bound for \(\lambda_1^L\), including the quantitative estimate (1.5), can be deduced from the recent results of Wang [16]. We include a direct derivation based on the strict convexity established therein.
\begin{theorem}\label{thm:oneD}
Let $\hat T$ be the equilateral triangle of the same area as $T$. Then
\begin{equation}\label{eq:oneD}
 \lambda_1^{S}(T)\le\lambda_1^{S}(\hat{T})=\lambda_1^{L}(\hat{T})\le\lambda_1^{L}(T).
\end{equation}
Equality holds in either inequality if and only if $T$ is equilateral. Moreover, if $\alpha$
denotes the largest angle of $T$, then for the Dirichlet condition on a longest side we have
\begin{equation}\label{eq:angular}
 \lambda_1^{L}(T)\ge\frac{3\alpha}{\pi}\lambda_1^{S}(\hat{T}),
\end{equation}
with equality if and only if $T$ is equilateral.
\end{theorem}

Let $s$ denote the side length of $\hat T$, let $a\ge b\ge c$ be the side lengths of $T$, and let
$h$ be the altitude to a longest side of $T$. Our final result establishes the nonexistence of
optimal domains for the four problems $\inf_{T\in\mathcal{T}_A}\lambda_1^S(T)$,
$\inf_{T\in\mathcal{T}_A}\lambda_1^M(T)$, $\sup_{T\in\mathcal{T}_A}\lambda_1^M(T)$ and
$\sup_{T\in\mathcal{T}_A}\lambda_1^L(T)$. We also obtain sharp bounds for $c^2\lambda_1^M(T)$.

\begin{theorem}\label{thm:middle}
With the above notation, we have
\[
 \inf_{T\in\mathcal{T}_A}\lambda_1^S(T)=\inf_{T\in\mathcal{T}_A}\lambda_1^M(T)=0,\qquad
 \sup_{T\in\mathcal{T}_A}\lambda_1^M(T)=\sup_{T\in\mathcal{T}_A}\lambda_1^L(T)=+\infty .
\]
Furthermore,
\begin{equation}\label{eq:middle}
 \frac{\pi^2}{4}<c^2\lambda_1^M(T)\le s^2\lambda_1^M(\hat T).
\end{equation}
Equality holds in the upper bound if and only if $T$ is equilateral. The constant $\pi^2/4$ in the
lower bound is optimal.
\end{theorem}

Since $s^2\lambda_1^M(\hat T)$ is independent of the area of $\hat T$, Theorem~\ref{thm:middle}
gives sharp lower and upper bounds for $c^2\lambda_1^M(T)$.

\section{Proof of Theorem~\ref{thm:main}}\label{sec:spectrum}
Let $T$ have vertices $A=(0,0)$, $B=(c,0)$ and $C=(p,h)$, where $h>0$ and $AB$ is a chosen
shortest side. Write $\sigma(x,y)=(x,-y)$ and $C'=\sigma(C)$. Thus $\sigma(T)$ is the reflection
of $T$ across $AB$. Let $K$ be the open set obtained by taking the interior of the union of the
two closed triangles, that is,
\[
 K=\operatorname{int}\bigl(\overline T\cup\overline{\sigma(T)}\bigr).
\]
Then $|K|=2|T|=ch$. We treat nonobtuse and obtuse triangles separately.
\subsection{Nonobtuse triangles, including right triangles}\label{sec:nonobtuse}
\begin{figure}[htbp]
\centering
\begingroup\setlength{\unitlength}{1mm}
\begin{picture}(136,48)
\linethickness{.65pt}
{\color{Dedge}
\qbezier(8,24)(11,33)(14,42)
\qbezier(14,42)(20,33)(26,24)
\qbezier(58,24)(61,33)(64,42)
\qbezier(64,42)(70,33)(76,24)
\qbezier(58,24)(61,15)(64,6)
\qbezier(64,6)(70,15)(76,24)
\qbezier(109,24)(113.5,33)(118,42)
\qbezier(118,42)(122.5,33)(127,24)
\qbezier(109,24)(113.5,15)(118,6)
\qbezier(118,6)(122.5,15)(127,24)}
\linethickness{.35pt}
\multiput(8,24)(2,0){9}{\line(1,0){1.2}}
\multiput(58,24)(2,0){9}{\line(1,0){1.2}}
\multiput(109,24)(2,0){9}{\line(1,0){1.2}}
\multiput(118,6)(0,2){18}{\line(0,1){1}}
\put(6,22){\makebox(0,0){$A$}}
\put(28,22){\makebox(0,0){$B$}}
\put(14,45){\makebox(0,0){$C$}}
\put(17,20){\makebox(0,0){$S$}}
\put(16,31){\makebox(0,0){$T$}}
\put(35,24){\vector(1,0){15}}
\put(42.5,28){\makebox(0,0){$\sigma$}}
\put(55,24){\makebox(0,0){$A$}}
\put(79,24){\makebox(0,0){$B$}}
\put(64,45){\makebox(0,0){$C$}}
\put(64,2){\makebox(0,0){$C'$}}
\put(66,31){\makebox(0,0){$T$}}
\put(66,18){\makebox(0,0){$\sigma(T)$}}
\put(85,24){\vector(1,0){15}}
\put(92.5,30){\makebox(0,0){\shortstack{\scriptsize Steiner\\[-1pt]\scriptsize symmetrization}}}
\put(121,31){\makebox(0,0){$h$}}
\put(113.8,21){\makebox(0,0){\small $c/2$}}
\put(128,10){\makebox(0,0){$R$}}
\end{picture}
\endgroup
\caption{Reflection across $AB$ and horizontal Steiner symmetrization.}
\label{fig:reflection}
\end{figure}
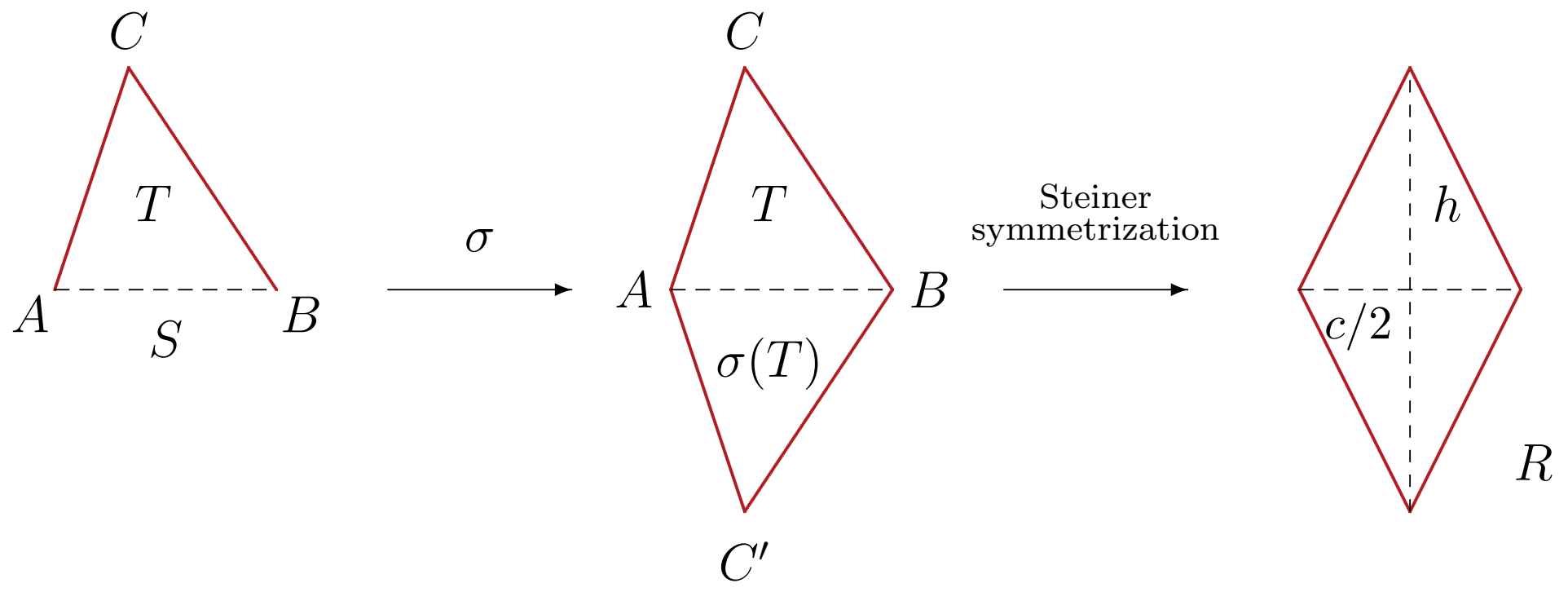

As shown in Figure~\ref{fig:reflection}, the sides $AC,BC$ and their reflections $AC',BC'$ form
the boundary of $K$. Solid red lines indicate Dirichlet sides and dashed black lines indicate
Neumann sides. Without loss of generality, assume that $|AC|\le |BC|$.

Let $u$ be a first eigenfunction corresponding to $\lambda_1^{LM}(T)$. Then $u|_{BC\cup AC}=0$. We
extend $u$ evenly across $AB$ by setting
\begin{equation}\label{eq2.1}
f(x)=
 \begin{cases}
 u(x),&x\in T,\\
 u(\sigma x),&x\in \sigma(T).
 \end{cases}
\end{equation}
The traces of $f$ from the two sides of $AB$ agree, and its trace vanishes on $AC,BC,AC'$ and
$BC'$. Hence $f\in W^{1,2}_0(K)$. By reflection symmetry,
\[
 \int_{\sigma(T)} f^2\dA=\int_T u^2\dA,\qquad
 \int_{\sigma(T)}|\nabla f|^2\dA=\int_T|\nabla u|^2\dA .
\]
Taking $f$ as a test function for the first Dirichlet eigenvalue of the Laplacian on $K$, we obtain
\begin{equation}\label{eq2.2}
 \begin{aligned}
 \lambda_1(K)&\le\frac{\int_K|\nabla f|^2\dA}{\int_K f^2\dA}
 =\frac{\int_T|\nabla u|^2\dA+\int_{\sigma(T)}|\nabla f|^2\dA}
        {\int_Tu^2\dA+\int_{\sigma(T)} f^2\dA}\\
 &=\frac{2\int_T|\nabla u|^2\dA}{2\int_T u^2\dA}=\lambda_1^{LM}(T).
 \end{aligned}
\end{equation}

Conversely, let $v\in W^{1,2}_0(K)$. Restrict $v$ to $T$ and to $\sigma(T)$, and reflect the
latter restriction back onto $T$. Both $v|_T$ and $(v\circ\sigma)|_T$ have zero trace on $AC\cup
BC$. The variational principle therefore gives
\[
\lambda_1^{LM}(T)\int_T v^2\dA\le\int_T|\nabla v|^2\dA,
\]
and
\[
\lambda_1^{LM}(T)\int_{\sigma(T)} v^2\dA\le\int_{\sigma(T)}|\nabla v|^2\dA,
\]
Adding these inequalities yields
\[
\lambda_1^{LM}(T)\int_K v^2\dA\le\int_K|\nabla v|^2\dA.
\]
Since $v$ was arbitrary, another application of the variational principle gives
\[\lambda_1^{LM}(T)\le \lambda_1(K).\]
Combining this with \eqref{eq2.2}, we conclude that
\begin{equation}\label{eq2.3}
 \begin{aligned}
 \lambda_1(K)=\lambda_1^{LM}(T).
 \end{aligned}
\end{equation}
Since $T$ is nonobtuse, $p\ge0$. Write $|AC|=b$, $|BC|=a$, $|AB|=c$ and set $q=2h/c$. From
$a^2-b^2=(c-p)^2-p^2=c^2-2cp\ge0$ we obtain
\[
p\le \frac{c}{2}.
\]
Since $b\ge c$, we have
\[
\begin{aligned}
h^2=b^2-p^2\ge c^2-p^2\ge c^2-\frac{c^2}{4}=\frac{3}{4}c^2,
\end{aligned}
\]
and hence
\[
 q=\frac{2h}{c}\ge \sqrt{3}.
\]
Steiner symmetrization of $K$ with respect to the perpendicular bisector of $AB$ yields a rhombus
of the same area as $K$, with diagonals of lengths $2h$ and $c$, the former being the longer. Let
$R_q$ denote the rhombus of area $2|T|$ for which the ratio of the longer diagonal to the shorter
is $q$. By the Steiner symmetrization inequality,
\begin{equation}\label{eq2.4}
 \lambda_1(K)\ge \lambda_1(R_q).
\end{equation}
By a result of Huang et al.~\cite[Theorem~1.5]{Huang}, $\lambda_1(R_q)$ is strictly increasing in
$q$ at fixed area. Since $q\ge\sqrt3$, we have
\begin{equation}\label{eq2.5}
 \lambda_1(R_q)\ge \lambda_1(R_{\sqrt{3}}).
\end{equation}
Reflecting the equilateral triangle $\hat T$ across any one of its sides produces precisely the
rhombus $R_{\sqrt3}$. Arguing as in the proof of \eqref{eq2.3}, we find that
\begin{equation}\label{eq2.6}
 \lambda_1(R_{\sqrt{3}})=\lambda_1^{LM}(\hat{T}).
\end{equation}
Combining \eqref{eq2.3}--\eqref{eq2.6} gives $\lambda_1^{LM}(T)\ge\lambda_1^{LM}(\hat T)$. If
equality holds, strict monotonicity forces $q=\sqrt3$, or equivalently $h^2=3c^2/4$. Returning to
$h^2=b^2-p^2\ge c^2-p^2\ge3c^2/4$, we see that $b=c$ and $p=c/2$. Hence $a^2=(c-p)^2+h^2=c^2$, and
$T$ is equilateral. Conversely, equality clearly holds when $T$ is equilateral. This proves the
result for nonobtuse triangles.

\subsection{Obtuse triangles}\label{sec:obtuse}

\begin{figure}[htbp]
\centering
\begingroup\setlength{\unitlength}{1mm}
\begin{picture}(126,43)
\linethickness{.45pt}
\qbezier(18,21)(11.5,29)(5,37)
\qbezier(5,37)(21.5,29)(38,21)
\qbezier(38,21)(21.5,13)(5,5)
\qbezier(5,5)(11.5,13)(18,21)
\qbezier(85,5)(85,21)(85,37)
\qbezier(85,37)(95,29)(105,21)
\qbezier(105,21)(95,13)(85,5)
\multiput(18,21)(2,0){10}{\line(1,0){1}}
\multiput(85,21)(2,0){10}{\line(1,0){1}}
\multiput(28,4)(0,2){18}{\line(0,1){1}}
\multiput(95,4)(0,2){18}{\line(0,1){1}}
\put(47,21){\vector(1,0){26}}
\put(60,26){\makebox(0,0){$\tau_*=\log(1-2p/c)$}}
\put(15,21){\makebox(0,0){$A$}}
\put(41,21){\makebox(0,0){$B$}}
\put(3,40){\makebox(0,0){$C$}}
\put(3,2){\makebox(0,0){$C'$}}
\put(82,21){\makebox(0,0){$A$}}
\put(108,21){\makebox(0,0){$B$}}
\put(85,40){\makebox(0,0){$(0,h)$}}
\put(85,2){\makebox(0,0){$(0,-h)$}}
\put(33,6){\makebox(0,0){$K$}}
\put(105,6){\makebox(0,0){$K_{\tau_*}$}}
\linethickness{1.1pt}
\put(11.5,29){\line(1,0){10}}
\put(85,29){\line(1,0){10}}
\end{picture}
\endgroup
\caption{Continuous Steiner symmetrization in the horizontal direction. The thick segments show
sections of equal length at the same height.}
\label{fig:obtuse}
\end{figure}
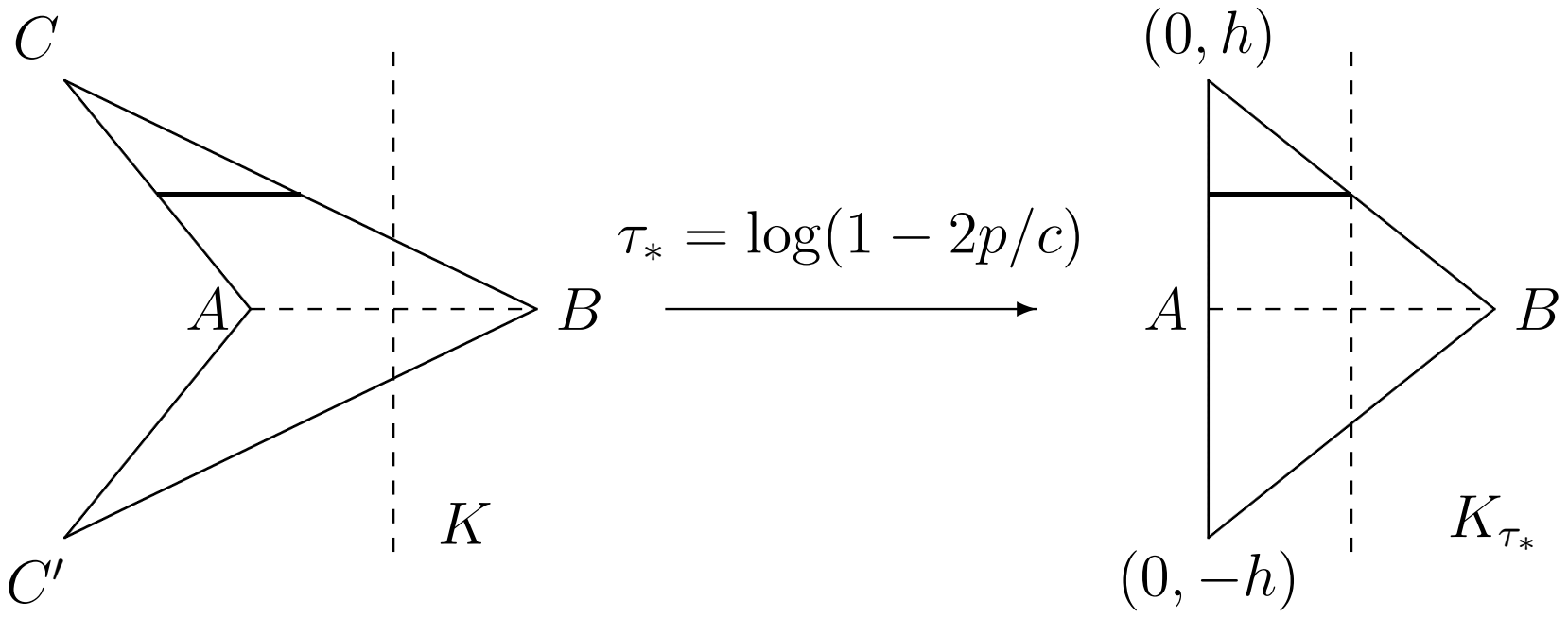

Since $AB$ is a shortest side of $T$, the obtuse angle must be at $A$ or $B$. Without loss of
generality, assume that $\angle A$ is obtuse. Then $A=(0,0)$, $B=(c,0)$ and $C=(p,h)$ with $p<0$
and $h>0$. As Figure~\ref{fig:obtuse} shows, the quadrilateral $K$ obtained by reflecting $T$
across $AB$ has an interior angle greater than $\pi$ at $A$. The argument in
\eqref{eq2.1}--\eqref{eq2.3} still applies. Extending the eigenfunction evenly across $AB$ and,
conversely, restricting test functions on $K$ to $T$ and $\sigma(T)$, we again obtain
\[
 \lambda_1^{LM}(T)=\lambda_1(K),\qquad |K|=2|T|=ch.
\]

We now apply continuous Steiner symmetrization to $K$ with respect to the perpendicular bisector
$x=c/2$ of $AB$. Denote the resulting domain at time $\tau$ by $K_\tau$. We first show that after
a finite time the quadrilateral $K$ becomes an isosceles triangle of the same area.

Indeed, for $|y|<h$, put $s=|y|/h$. By similarity of triangles, the endpoints of the horizontal
section of $K$ at height $y$ have $x$-coordinates
\[
 ps,\qquad c-(c-p)s.
\]
Thus the section has length $c(1-s)$, and the $x$-coordinate of its midpoint is
\[
 \frac{ps+c-(c-p)s}{2}=\frac c2+\left(p-\frac c2\right)s.
\]
Under continuous Steiner symmetrization~\cite[Section~3]{ButtazzoPratelli}, this section retains
its length, while the $x$-coordinate of its midpoint at time $\tau$ is
\[
 m_\tau(y)=\frac c2+\left(p-\frac c2\right)\mathrm e^{-\tau}s.
\]
The $x$-coordinate of its left endpoint is therefore
\[
 m_\tau(y)-\frac c2(1-s)
 =\left[\frac c2+\left(p-\frac c2\right)\mathrm e^{-\tau}\right]s.
\]
Since $p<0$, we may take $\tau_*=\log\bigl((c-2p)/c\bigr)>0$. At this time the last expression
vanishes for every $|y|<h$. All the left endpoints then lie on the line through $A$ perpendicular
to $AB$, so that
\begin{equation}\label{eq:stop}
 K_{\tau_*}=\left\{(x,y): |y|<h,\quad 0<x<c\left(1-\frac{|y|}{h}\right)\right\}.
\end{equation}
Thus $K_{\tau_*}$ is the isosceles triangle with vertices $(0,h)$, $(0,-h)$ and $B=(c,0)$, and
$|K_{\tau_*}|=ch=|K|$.

Let $\hat K$ be the equilateral triangle of the same area as $K$. The first Dirichlet eigenvalue
is nonincreasing under continuous Steiner symmetrization~\cite[Section~3]{ButtazzoPratelli}.
Applying the P\'olya--\Szego{} theorem~\cite{PolyaSzego} to the triangle $K_{\tau_*}$, we obtain
\begin{equation}\label{eq:triangle-comparison}
 \lambda_1(K)\ge\lambda_1(K_{\tau_*})\ge\lambda_1(\hat{K})=\frac{4\pi^2}{\sqrt3\,ch}.
\end{equation}
It remains to compare $\lambda_1(\hat K)$ and $\lambda_1(R_{\sqrt3})$. Reflecting the equilateral
triangle $\hat T$ of area $|T|$ across one of its sides gives the rhombus $R_{\sqrt3}$ of area
$2|\hat T|=ch=|\hat K|$. Let $D$ be the length of its longer diagonal and let $r$ be the ratio of
the shorter diagonal to the longer. Since the acute angles of this rhombus are $\pi/3$, we have
$r=1/\sqrt3$ and $rD^2/2=ch$. The estimate of Freitas and Siudeja~\cite[Theorem~3.2,
Eq.~(3.7)]{FreitasSiudeja} gives
\begin{equation}\label{eq:rhombus-spectrum-test}
 \begin{aligned}
 \lambda_1(R_{\sqrt3})
 &\le\frac{2\pi^2(1+r^2)-0.796\pi^2(1-r)^2}{r^2D^2}\\
 &=\frac{\pi^2}{250ch}\left(199+\frac{602}{\sqrt3}\right)
 <\frac{4\pi^2}{\sqrt3\,ch}=\lambda_1(\hat K).
 \end{aligned}
\end{equation}
It now follows from \eqref{eq2.6}, \eqref{eq:triangle-comparison} and
\eqref{eq:rhombus-spectrum-test} that
\[
 \lambda_1^{LM}(T)=\lambda_1(K)\ge\lambda_1(K_{\tau_*})
 \ge\lambda_1(\hat{K})>\lambda_1(R_{\sqrt3})=\lambda_1^{LM}(\hat{T}).
\]
This settles the obtuse case and completes the proof of Theorem~\ref{thm:main}.\hfill$\square$

\begin{remark}\label{rem:split}
We explain why the proof treats nonobtuse and obtuse triangles separately.

For any triangle $T$, Steiner symmetrization of the reflected domain $K$ with respect to the
perpendicular bisector of $AB$ produces a rhombus of the same area as $K$ with diagonals of
lengths $c$ and $2h$. As before, assume that $|AC|\le |BC|$. When $T$ is nonobtuse, the
inequalities $0\le p\le c/2$ and $b\ge c$ imply that $2h/c\ge\sqrt3$. When $\angle A$ is obtuse,
however, $p<0$, and $p\le c/2$ no longer implies $p^2\le c^2/4$. The estimate for $2h/c$ may
therefore fail.

For example, take $p=-c$ and $h=c/2$. Then $|AC|=\sqrt5\,c/2$ and $|BC|=\sqrt{17}\,c/2$, so $AB$
is still a shortest side. In this case $2h=c$, and symmetrization yields the square $R_1$. Since
$|R_1|=|R_{\sqrt3}|=ch$, strict monotonicity of the first Dirichlet eigenvalue with respect to the
ratio of the longer diagonal to the shorter gives
\[
 \lambda_1(R_1)<\lambda_1(R_{\sqrt3}).
\]
Thus the estimate $\lambda_1(K)\ge\lambda_1(R_1)$ does not imply that
$\lambda_1(K)\ge\lambda_1(R_{\sqrt3})$. This explains why \eqref{eq2.3} holds in both cases
whereas \eqref{eq2.5} cannot be applied directly to every obtuse triangle. In
Section~\ref{sec:obtuse} we therefore stop continuous Steiner symmetrization at the instant when
the reentrant angle becomes a straight angle and then consider the Dirichlet eigenvalue of the
resulting isosceles triangle.
\end{remark}

\section{Proof of Theorem~\ref{thm:oneD}}\label{sec:oneD}
For $0<\alpha<\pi$, let $T_\alpha$ be the isosceles triangle of apex angle $\alpha$ and area
$|T|$. Impose the Dirichlet condition on the base and the Neumann condition on the two equal
sides. For $0<\alpha<\pi/3$, the base is the shortest side, and the first mixed eigenvalue is
$\lambda_1^S(T_\alpha)$. For $\pi/3<\alpha<\pi$, the base is the longest side, and the first mixed
eigenvalue is $\lambda_1^L(T_\alpha)$. At $\alpha=\pi/3$, the triangle $T_{\pi/3}$ coincides with
the equilateral triangle $\hat T$, and $\lambda_1^S(T_\alpha)=\lambda_1^L(T_\alpha)$.

By Wang~\cite[Theorem~A]{Wang2026}, when the base carries the Dirichlet condition, the product of
the area of $T_\alpha$ and the corresponding first mixed eigenvalue is strictly convex in the apex
angle $\alpha$. Since $|T_\alpha|=|T|$ is independent of $\alpha$, the eigenvalue itself is
strictly convex in $\alpha$. Although we denote this eigenvalue by $\lambda_1^S(T_\alpha)$ on one
side of $\pi/3$ and by $\lambda_1^L(T_\alpha)$ on the other, the Dirichlet condition is always
imposed on the base opposite the apex angle.
\subsection{A lower bound for a Dirichlet condition on a longest side}\label{sec:minD}
We first consider $\lambda_1^L(T)$. Let $\alpha$ be the angle opposite a longest side of $T$.
Clearly, $\alpha\ge\pi/3$. The triangles $T$ and $T_\alpha$ have the same area, and in both
triangles the angle opposite the Dirichlet side is $\alpha$. Hence
\cite[Proposition~2.2]{Wang2026} gives
\[
 \lambda_1^L(T)\ge\lambda_1^L(T_\alpha).
\]
It remains to compare $\lambda_1^L(T_\alpha)$ and $\lambda_1^L(\hat T)$. If $\alpha=\pi/3$, all
three angles of $T$ are at most $\pi/3$, so $T$ is equilateral. We may therefore assume that
$\alpha>\pi/3$.

We first show that $\lambda_1^S(T_\beta)$ tends to zero as $\beta$ tends to zero. In fact, Wang proved this fact in \cite{Wang2026}, for the reader's convenience, we restate the proof here.For
$0<\beta<\pi/3$, place the base of the isosceles triangle $T_\beta$ on the $x$-axis and denote the
altitude to the base by $H$. Since the base has length $2H\tan(\beta/2)$, we have
\[
 |T|=|T_\beta|=H^2\tan\frac{\beta}{2}.
\]
The base is now the shortest side. The test function $u(x,y)=y$ vanishes on the base. Since the
horizontal section of $T_\beta$ at height $y$ has length $2(H-y)\tan(\beta/2)$, we have
\[
 \int_{T_\beta}|\nabla u|^2\dA=|T|,\qquad
 \int_{T_\beta}u^2\dA
 =2\tan\frac{\beta}{2}\int_0^H y^2(H-y)\,\mathrm dy
 =\frac{|T|H^2}{6}.
\]
The variational principle thus gives
\[
 0<\lambda_1^S(T_\beta)\le\frac6{H^2}
 =\frac6{|T|}\tan\frac{\beta}{2}.
\]
Letting $\beta$ tend to zero yields $\displaystyle\lim_{\beta\downarrow0}\lambda_1^S(T_\beta)=0$.

Thus, with the Dirichlet condition on the base, the first mixed eigenvalue extends to a continuous
convex function of the apex angle on $[0,\pi)$ by assigning it the value zero at the origin. Since
$0<\pi/3<\alpha$ and
\[
 \frac{\pi}{3}=\left(1-\frac{\pi}{3\alpha}\right)0+\frac{\pi}{3\alpha}\alpha,
\]
convexity and the preceding limit yield
\[
 \lambda_1^L(\hat T)=\lambda_1^L(T_{\pi/3})
 \le\frac{\pi}{3\alpha}\lambda_1^L(T_\alpha).
\]
If equality held, the graph of this convex function would meet the chord joining its endpoints
over $[0,\alpha]$ at an interior point. It would then coincide with the chord throughout
$[0,\alpha]$, contradicting strict convexity on $(0,\alpha)$. Thus for $\alpha>\pi/3$ we have
\[
 \lambda_1^L(T_\alpha)>\frac{3\alpha}{\pi}\lambda_1^L(\hat T).
\]
Combining this with the comparison between $T$ and $T_\alpha$ and recalling the case
$\alpha=\pi/3$, we obtain
\[
 \lambda_1^L(T)\ge\lambda_1^L(T_\alpha)
 \ge\frac{3\alpha}{\pi}\lambda_1^S(\hat T)\ge\lambda_1^L(\hat T).
\]
This proves \eqref{eq:angular} and the right-hand inequality in \eqref{eq:oneD}. In each
inequality, equality holds if and only if $T$ is equilateral.

In particular, for $\alpha=\pi/2$, the triangle $T_{\pi/2}$ is the right isosceles triangle of the
same area as $\hat T$, with the Dirichlet condition on its hypotenuse. Since $\pi/2>\pi/3$, we
have
\begin{equation}\label{eq:angle90}
 \lambda_1^L(T_{\pi/2})>\frac32\lambda_1^L(T_{\pi/3})
 =\frac32\lambda_1^S(\hat T).
\end{equation}
We shall use this inequality in the next subsection.

\subsection{An upper bound for a Dirichlet condition on a shortest side}\label{sec:maxD}

\begin{figure}[htbp]
\centering
\begingroup
\setlength{\unitlength}{1mm}
\begin{picture}(140,35)
\linethickness{.55pt}
\put(3,6){\line(1,0){32}}
\put(54,6){\line(1,0){32}}
\qbezier(108.105,6)(121,6)(133.895,6)
\qbezier(3,6)(14.5,15)(26,24)
\qbezier(54,6)(62,15)(70,24)
\qbezier(108.105,6)(114.5525,17.167)(121,28.334)
{\color{Dedge}\linethickness{1.25pt}
\qbezier(26,24)(30.5,15)(35,6)
\qbezier(70,24)(78,15)(86,6)
\qbezier(121,28.334)(127.4475,17.167)(133.895,6)}
\linethickness{.35pt}
\multiput(19,6)(0,2){9}{\line(0,1){1}}
\multiput(70,6)(0,2){9}{\line(0,1){1}}
\multiput(121,6)(0,2){11}{\line(0,1){1}}
\put(26,24){\vector(-1,0){7}}
\put(19,24){\circle*{.65}}
\put(19,27){\makebox(0,0){$A_0$}}
\put(26,27){\makebox(0,0){$A$}}
\put(70,27){\makebox(0,0){$A_0$}}
\put(121,31.5){\makebox(0,0){$\hat{A}$}}
\put(3,3){\makebox(0,0){$C$}}
\put(35,3){\makebox(0,0){$B$}}
\put(54,3){\makebox(0,0){$C$}}
\put(86,3){\makebox(0,0){$B$}}
\put(70,3){\makebox(0,0){$O$}}
\put(14,10){\makebox(0,0){$T$}}
\put(64,10){\makebox(0,0){$I_z$}}
\put(115,11){\makebox(0,0){$\hat T$}}
\put(73,12){\makebox(0,0){$z$}}
\put(124.5,12){\makebox(0,0){$\hat{h}$}}
\put(37,14){\vector(1,0){15}}
\put(44.5,18){\makebox(0,0){$p\to0$}}
\put(104,14){\vector(-1,0){16}}
\put(96,18){\makebox(0,0){$\Phi_t$}}
\end{picture}
\endgroup
\caption{Three triangles of equal area. Moving $A$ to $A_0$ in $T$ or stretching $\hat T$
horizontally and compressing it vertically yields $I_z$. The solid red lines indicate the
Dirichlet sides.}
\label{fig:slide}
\end{figure}
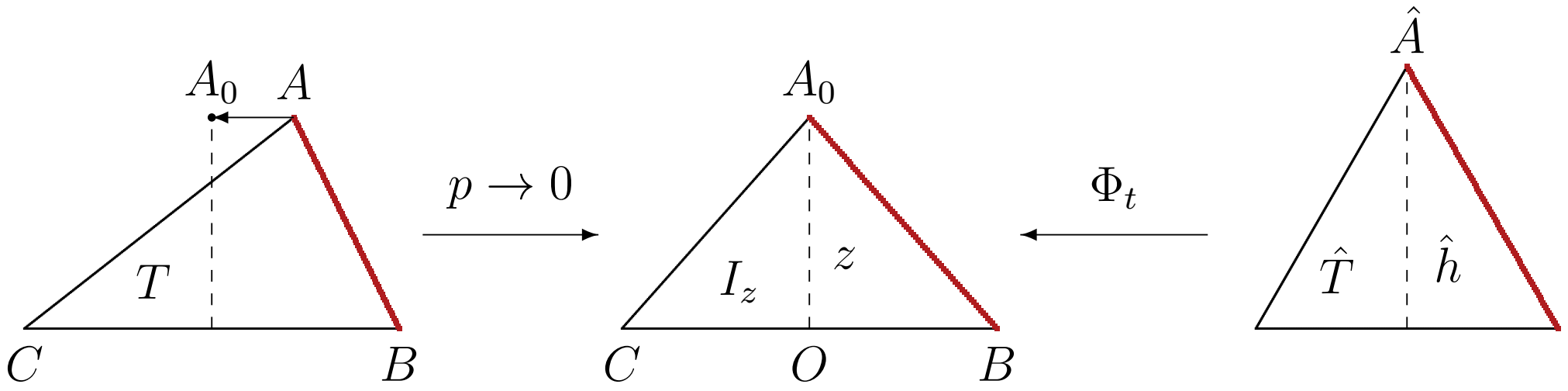

As in Figure~\ref{fig:slide}, let $BC$ be a longest side and $AB$ a shortest side. Take
$C=(-d,0)$, $B=(d,0)$ and $A=(p,z)$ with $z>0$. Since $|AB|\le|AC|\le|BC|$, we have
\[
 (d-p)^2+z^2\le(d+p)^2+z^2\le4d^2,
\]
whence $0\le p<d$ and $0<z\le\sqrt3\,d$. Move the vertex $A$ along the line parallel to $BC$ to
the point $A_0=(0,z)$, and denote the resulting isosceles triangle by $I_z$. Clearly,
$|I_z|=|T|=dz$ and $|A_0B|=|A_0C|\le|BC|$. Keep $B,C$ and $z$ fixed. In the notation of Chen, Gui
and Yao~\cite[Lemma~4.2]{CGY}, taking $C$ and $B$ as the left and right endpoints of the base
gives the parameters $(d+p)/(2d)$ and $z/(2d)$. As $p$ increases in $[0,d)$, the first parameter
increases from $1/2$ and remains below $1$, while the second stays fixed. The lemma therefore
implies that the first mixed eigenvalue with the Dirichlet condition on $AB$ is strictly
decreasing in $p$. Hence
\begin{equation}\label{eq:slideD}
 \lambda_1^S(T)\le\lambda_1^S(I_z),\qquad \text{with equality if and only if }p=0.
\end{equation}
It remains to compare $\lambda_1^S(I_z)$ and $\lambda_1^S(\hat T)$. We distinguish two cases
according to whether the apex angle $\angle CA_0B$ is acute.

\noindent{\bfseries (i) $0<z\le d$.}\quad
In this case $\angle CA_0B$ is right or obtuse. Write $O=(0,0)$ and set
\begin{equation}\label{eq:pieceD}
 v(x,y)=\begin{cases}
  1-(x+y)/z,&x\le0,\\
  1-y/z-x/d,&x\ge0.
 \end{cases}
\end{equation}
The two expressions for $v$ agree on $OA_0$, and $v|_{A_0B}=0$. Hence $v$ is an admissible test
function for $\lambda_1^S(I_z)$. Its values at $C,O,A_0$ and $B$ are $1+d/z,1,0$ and $0$,
respectively. For $0\le y\le z$, the horizontal sections of $COA_0$ and $BOA_0$ at height $y$ both
have length $d(1-y/z)$. Integrating the square of each expression in \eqref{eq:pieceD} along these
sections and then with respect to $y$ gives
\[
 \int_{COA_0}v^2\dA=\frac{dz}{12}\left(3+\frac{3d}z+\frac{d^2}{z^2}\right),
 \qquad\int_{BOA_0}v^2\dA=\frac{dz}{12}.
\]
Since $|\nabla v|^2$ equals $2/z^2$ on the first triangle and $1/d^2+1/z^2$ on the second, we have
\[
 \int_{I_z}v^2\dA=\frac{dz}{12}\left(4+\frac{3d}z+\frac{d^2}{z^2}\right),\qquad
 \int_{I_z}|\nabla v|^2\dA=\frac{dz}{2}\left(\frac1{d^2}+\frac3{z^2}\right).
\]
By the variational principle,
\[
 |T|\lambda_1^S(I_z)
 \le\frac{6z(z^2+3d^2)}{d(4z^2+3dz+d^2)}
 =3-\frac{3(d-z)[z^2+(d-z)^2]}{d(4z^2+3dz+d^2)}\le3.
\]

On the other hand, successive even reflections of $\hat T$ across the sides carrying the Neumann
condition yield six equilateral triangles that tile a regular hexagon $H$. The six Dirichlet sides
form precisely $\partial H$. Restricting test functions on the hexagon to the six triangles and
arguing as in the proof of \eqref{eq2.3}, we obtain $\lambda_1^S(\hat T)=\lambda_1(H)$. The
Faber--Krahn inequality~\cite{PolyaSzego} now gives
\begin{equation}\label{eq:hexD}
 |\hat T|\lambda_1^S(\hat T)=\frac{|H|\lambda_1(H)}6
 \ge\frac{\pi j_{0,1}^2}{6}>3,
\end{equation}
where $j_{0,1}=2.4048\ldots$ is the first positive zero of the Bessel function $J_0$. Since
$|T|=|\hat T|$, we conclude that $\lambda_1^S(I_z)<\lambda_1^S(\hat T)$.

\noindent{\bfseries (ii) $d<z\le\sqrt3\,d$.}\quad
In this case $\angle CA_0B$ is acute. As in Figure~\ref{fig:slide}, take the vertices of $\hat T$
to be $(-\hat d,0)$, $(\hat d,0)$ and $\hat A=(0,\hat h)$, where $\hat h=\sqrt3\,\hat d$. For
$t>0$, consider the area-preserving map
\[
 \Phi_t(\hat{x},\hat{y})=(\hat{x}/\sqrt t,\sqrt t\,\hat{y}).
\]
The resulting isosceles triangle has base $2\hat d/\sqrt t$ and altitude $\sqrt{3t}\,\hat d$. Thus
$t=1/\sqrt3$ gives $T_{\pi/2}$. For $t=z/(\sqrt3\,d)$, the identity $\sqrt3\,\hat d^2=dz$ shows
that the image is precisely $I_z$.

Let $U$ be a positive first mixed eigenfunction on $\hat T$ with the Dirichlet condition on one
side and the Neumann condition on the other two. Let $\tau$ be a unit tangent vector to the
Dirichlet side. Set
\begin{equation}\label{eq:rhoD}
 \rho=\frac{\int_{\hat T}|\partial_\tau U|^2\dA}{\int_{\hat T}|\nabla U|^2\dA}.
\end{equation}
Since $\hat T$ is equilateral, $\rho$ is independent of the choice of Dirichlet side. Put
$v=U\circ\Phi_t^{-1}$. Then $v$ vanishes on the corresponding side of the image triangle. The
chain rule and the identity $\det D\Phi_t=1$ give
\[
 \int_{\Phi_t(\hat T)}v^2\dA=\int_{\hat T}U^2\dA,\qquad
 \int_{\Phi_t(\hat T)}|\nabla v|^2\dA
 =t\int_{\hat T}U_{\hat{x}}^2\dA+\frac1t\int_{\hat T}U_{\hat{y}}^2\dA.
\]

First impose the Dirichlet condition on the base of $\hat T$ and take $t=1/\sqrt3$. The base
becomes the hypotenuse of $T_{\pi/2}$, and $\partial_\tau U=U_{\hat{x}}$. By \eqref{eq:angle90}
and the variational principle,
\[
 \frac32<\frac{\lambda_1^L(T_{\pi/2})}{\lambda_1^S(\hat T)}
 \le\frac{\rho}{\sqrt3}+\sqrt3(1-\rho)=\sqrt3-\frac{2\rho}{\sqrt3}.
\]
It follows that
\begin{equation}\label{eq:rhoBound}
 \rho<\frac32-\frac{3\sqrt3}{4}.
\end{equation}

Next impose the Dirichlet condition on the right sloping side of $\hat T$ and take
$t=z/(\sqrt3\,d)$. This side is mapped onto $A_0B$. Again let $U$ denote the corresponding
positive first mixed eigenfunction on $\hat T$, and let $n$ be a unit normal to the right sloping
side. The function $U$ is symmetric about the perpendicular bisector of this side. Under
reflection across this line, $\partial_\tau U$ is odd and $\partial_n U$ is even. Hence
$\int_{\hat T}(\partial_\tau U)(\partial_n U)\dA=0$. Since the side makes an angle of $\pi/3$ with
the horizontal, suitable orientations of $\tau$ and $n$ give $U_{\hat{x}}=\tfrac12\partial_\tau
U+\tfrac{\sqrt3}{2}\partial_n U$. Squaring, integrating and using \eqref{eq:rhoD} and
\eqref{eq:rhoBound}, we obtain
\begin{equation}\label{eq:thetaD}
 \theta:=\frac{\int_{\hat T}U_{\hat{x}}^2\dA}{\int_{\hat T}|\nabla U|^2\dA}
 =\frac14\rho+\frac34(1-\rho)>\frac{3\sqrt3}{8}.
\end{equation}
Applying the preceding integral identities and the variational principle once more, we find that
\[
 \frac{\lambda_1^S(I_z)}{\lambda_1^S(\hat T)}
 \le t\theta+\frac{1-\theta}{t}
 =1-\frac{1-t}{t}\bigl((1+t)\theta-1\bigr).
\]
Since $1/\sqrt3<t\le1$, we have $(1+t)\theta>3(\sqrt3+1)/8>1$. Thus
$\lambda_1^S(I_z)\le\lambda_1^S(\hat T)$, with equality if and only if $t=1$, or equivalently
$z=\sqrt3\,d$.

Combining this with \eqref{eq:slideD} and case~(i), we obtain $\lambda_1^S(T)\le\lambda_1^S(\hat
T)$, with equality if and only if $p=0$ and $z=\sqrt3\,d$, that is, if and only if $T$ is
equilateral.\hfill$\square$

\section{Proof of Theorem~\ref{thm:middle}}\label{sec:thin}

Let $T$ have vertices $A=(0,0)$, $B=(p,v)$ and $C=(b,0)$, where $v>0$, $|AB|=c$, $|BC|=a$ and
$c\le b\le a$. Impose the Dirichlet condition on $AC$ and the Neumann condition on $AB$ and $BC$.
The first mixed eigenvalue is then $\lambda_1^M(T)$.

\subsection{Nonexistence of optimal domains}

By \eqref{eq:order}, every triangle $T$ satisfies
\[
 0<\lambda_1^S(T)\le\lambda_1^M(T)\le\lambda_1^L(T).
\]
Thus it suffices to show that at fixed area $\lambda_1^M(T)$ can be arbitrarily small and
arbitrarily large.

First suppose that $\angle BAC\ge\pi/2$. Let the line through $A$ perpendicular to $AB$ meet $BC$
at $D$. Then $D$ lies on the segment $BC$ and coincides with $C$ when $\angle BAC=\pi/2$. On the
triangle $ABD$, let $w$ be the distance to the line $AD$, and put $w=0$ on the remainder of $T$.
Since the two expressions for $w$ agree on $AD$ and $w$ vanishes on $AC$, it is an admissible test
function for $\lambda_1^M(T)$. The distance from $B$ to $AD$ is $c$, so
\[
 \int_T|\nabla w|^2\dA=|ABD|,\qquad
 \int_Tw^2\dA=\int_0^ct^2|AD|\left(1-\frac tc\right)\mathrm dt
 =\frac{c^2}6|ABD|.
\]
The variational principle gives
\begin{equation}\label{eq:obtuseM}
 \lambda_1^M(T)\le\frac6{c^2}.
\end{equation}

In particular, consider a family of isosceles triangles of fixed area with $|AB|=|AC|=c$ and
$\angle BAC=\alpha>\pi/2$. Here $AB$ and $AC$ are the equal sides and $BC$ is the longest side.
The identity
\[
 2|T|=c^2\sin\alpha
\]
shows that $c$ tends to infinity as $\alpha$ tends to $\pi$. From \eqref{eq:obtuseM} and the
ordering of the eigenvalues we obtain
\[
 \inf_{T\in\mathcal T_A}\lambda_1^S(T)
 =\inf_{T\in\mathcal T_A}\lambda_1^M(T)=0.
\]

We next show that $\lambda_1^M(T)$ can be arbitrarily large. For an arbitrary triangle $T$, let
$u$ be a positive first eigenfunction corresponding to $\lambda_1^M(T)$ and let $e$ be a unit
vector parallel to $AB$. A line through an interior point of $T$ parallel to $AB$ cuts out a
segment with one endpoint on $AC$ and the other on $BC$. By similarity, its length is strictly
less than $c$. On each such segment, $u$ vanishes at the endpoint on $AC$, so the one-dimensional
Poincar\'e inequality with one fixed endpoint applies. Integrating in the direction perpendicular
to $AB$ gives
\[
 \lambda_1^M(T)\int_Tu^2\dA=\int_T|\nabla u|^2\dA
 \ge\int_T|\partial_e u|^2\dA
 >\frac{\pi^2}{4c^2}\int_Tu^2\dA.
\]
Hence
\begin{equation}\label{eq:strictM}
 \lambda_1^M(T)>\frac{\pi^2}{4c^2}.
\end{equation}

Consider a family of right triangles of fixed area with $\angle BAC=\pi/2$, $|AB|=c$ and
$|AC|=b=2|T|/c$. For all sufficiently small $c$, we have $c<b<a$, so $AC$ is the intermediate
side. As $c$ tends to zero, \eqref{eq:strictM} shows that $\lambda_1^M(T)$ tends to infinity.
Since $\lambda_1^L(T)\ge\lambda_1^M(T)$, we obtain
\[
 \sup_{T\in\mathcal T_A}\lambda_1^M(T)
 =\sup_{T\in\mathcal T_A}\lambda_1^L(T)=+\infty.
\]
All these mixed eigenvalues are finite and positive on every nondegenerate triangle. Thus none of
the four variational problems admits an optimal domain.

\subsection{Sharp bounds for \texorpdfstring{$c^2\lambda_1^M(T)$}{the scaled eigenvalue}}

The lower bound in \eqref{eq:middle} follows from \eqref{eq:strictM}. For the family of right
triangles just considered, we now show that $c^2\lambda_1^M(T)$ tends to $\pi^2/4$ as $c$ tends to
zero, even though $\lambda_1^M(T)$ tends to infinity.

Indeed, in this case $B=(0,c)$ and $C=(b,0)$. Set $r=\sqrt{bc}$. Since $bc=2|T|$, the quantity $r$
is constant. For sufficiently small $c$ we have $r<b/2$. Take
\[
 w(x,y)=
 \begin{cases}
 \displaystyle\cos\frac{\pi x}{2r}\sin\frac{\pi y}{2c},&0\le x\le r,\\
 0,&r<x\le b.
 \end{cases}
\]
Clearly, $w$ vanishes on $AC$, and the two expressions agree at $x=r$. For $0\le x\le r$, the
vertical section of $T$ at $x$ has length $c(1-x/b)$. Thus
\[
 \int_0^{c(1-x/b)}\sin^2\frac{\pi y}{2c}\,\mathrm dy
 \ge\int_0^c\sin^2\frac{\pi y}{2c}\,\mathrm dy-\frac{cr}b
 =\frac c2\left(1-\frac{2r}b\right).
\]
Multiplying both sides by $\cos^2(\pi x/(2r))$ and integrating with respect to $x$ from $0$ to
$r$, we obtain
\[
 \int_Tw^2\dA\ge\frac{rc}4\left(1-\frac{2r}b\right).
\]
On the other hand, enlarging the domain of integration in the Dirichlet integral from
$T\cap\{0<x<r\}$ to the rectangle $(0,r)\times(0,c)$ gives
\[
 \int_T|\nabla w|^2\dA\le\frac{rc}4
 \left(\frac{\pi^2}{4r^2}+\frac{\pi^2}{4c^2}\right).
\]
Hence \eqref{eq:strictM} and the variational principle yield
\[
 \frac{\pi^2}4<c^2\lambda_1^M(T)
 \le\frac{\pi^2}4\frac{1+c^2/r^2}{1-2r/b}.
\]
As $c$ tends to zero, $b$ tends to infinity, and thus $c^2\lambda_1^M(T)$ tends to $\pi^2/4$. This
proves the optimality of the constant in the lower bound.

We turn to the upper bound in \eqref{eq:middle}. Let $\hat T$ be the equilateral triangle of the
same area as $T$, with side length $s$ and altitude $\hat h=\sqrt3\,s/2$. By \eqref{eq:hexD},
\[
 s^2\lambda_1^M(\hat T)=\frac4{\sqrt3}|\hat T|\lambda_1^S(\hat T)>4\sqrt3>6.
\]
Thus, if $p\le0$, or equivalently $\angle BAC\ge\pi/2$, it follows from \eqref{eq:obtuseM} that
\[
 c^2\lambda_1^M(T)\le6<s^2\lambda_1^M(\hat T).
\]

Suppose henceforth that $p>0$. Since $p^2+v^2=c^2$, the inequality $a^2=(b-p)^2+v^2\ge b^2$ implies
\begin{equation}\label{eq:projectionM}
 0<p\le\frac{c^2}{2b}\le\frac c2.
\end{equation}
Use coordinates $(\hat{x},\hat{y})$ on $\hat T$ and take its vertices to be $(0,0)$, $(s,0)$ and
$(s/2,\hat h)$. Let $U$ be the positive first mixed eigenfunction on $\hat T$ with the Dirichlet
condition on the base, normalized by $\int_{\hat T}U^2\dA=1$. By symmetry of $U$ about the line
$\hat{x}=s/2$ and by \eqref{eq:rhoD} and \eqref{eq:rhoBound}, we have
\[
 \int_{\hat T}U_{\hat{x}}U_{\hat{y}}\dA=0,\qquad
 \rho=\frac{\int_{\hat T}U_{\hat{x}}^2\dA}{\int_{\hat T}|\nabla U|^2\dA}<\frac12.
\]
Proceeding as in Section~\ref{sec:maxD}, set
\[
 x=\frac bs\hat{x}+\frac{p-b/2}{\hat h}\hat{y},\qquad y=\frac v{\hat h}\hat{y},\qquad
 w(x,y)=U(\hat{x},\hat{y}).
\]
This map takes the three vertices of $\hat T$ to $A,C$ and $B$, respectively, and $w|_{AC}=0$.
Since $bv=s\hat h$, the map preserves area, so $\int_Tw^2\dA=1$. Moreover,
\[
 w_x=\frac sbU_{\hat{x}},\qquad
 w_y=-\frac{s(p-b/2)}{bv}U_{\hat{x}}+\frac{\hat h}vU_{\hat{y}},
\]
Squaring these two identities, adding and integrating, and using $\int_{\hat
T}U_{\hat{x}}U_{\hat{y}}\dA=0$, we find that
\[
 \int_T|\nabla w|^2\dA
 =\frac{s^2}{v^2}\left[
 \frac{v^2+(p-b/2)^2}{b^2}\int_{\hat T}U_{\hat{x}}^2\dA
 +\frac34\int_{\hat T}U_{\hat{y}}^2\dA\right].
\]
Since $\int_{\hat T}|\nabla U|^2\dA=\lambda_1^M(\hat T)$, the variational principle gives
\begin{equation}\label{eq:upperM}
 \frac{v^2\lambda_1^M(T)}{s^2\lambda_1^M(\hat T)}
 \le\rho\frac{v^2+(p-b/2)^2}{b^2}+\frac34(1-\rho).
\end{equation}

Recall that $b\ge c$ and that \eqref{eq:projectionM} implies $c^2-bp>0$. Hence
\[
 \frac{v^2+(p-b/2)^2}{b^2}
 =\frac14+\frac{c^2-bp}{b^2}
 \le\frac14+\frac{c^2-cp}{c^2}
 =\frac54-\frac pc.
\]
It follows from \eqref{eq:upperM}, $\rho<1/2$ and $0<p\le c/2$ that
\[
 \begin{aligned}
 \frac{v^2\lambda_1^M(T)}{s^2\lambda_1^M(\hat T)}
 &\le\frac34+\rho\left(\frac12-\frac pc\right)\\
 &\le\frac34+\left(\frac12+\frac pc\right)\left(\frac12-\frac pc\right)
 =1-\frac{p^2}{c^2}=\frac{v^2}{c^2}.
 \end{aligned}
\]
Dividing both sides by $v^2$ and rearranging gives $c^2\lambda_1^M(T)\le s^2\lambda_1^M(\hat T)$.

If equality holds, then $\rho<1/2<1/2+p/c$ forces $p=c/2$. It follows from \eqref{eq:projectionM}
that $b=c$. Thus $a^2=b^2-2bp+c^2=c^2$, and $T$ is equilateral. Conversely, equality clearly holds
when $T$ is equilateral. This completes the proof of Theorem~\ref{thm:middle}.\hfill$\square$

\vspace{1em}
\begin{center}
\textsc{Use of AI tools}
\end{center}
\vspace{0.3em}

\noindent The authors used AI tools to help identify certain test functions, search the literature, and polish the language of the paper. The authors are responsible for all content.


\begin{thebibliography}{9999}

\bibitem{Aldeghi} N. Aldeghi, J. Rohleder,
\emph{Inequalities between the lowest eigenvalues of Laplacians with mixed boundary conditions},
J. Math. Anal. Appl. {\bf 524(1)} (2023) 127078.

\bibitem{ButtazzoPratelli} G. Buttazzo, A. Pratelli,
\emph{An application of the continuous Steiner symmetrization to Blaschke--Santal\`o diagrams},
ESAIM Control Optim. Calc. Var. {\bf 27} (2021) 36.

\bibitem{CGY} H. B. Chen, C. F. Gui, R. F. Yao,
\emph{Uniqueness of critical points of the second Neumann eigenfunctions on triangles},
Invent. Math. {\bf 244} (2026) 299--353.

\bibitem{Daners} D. Daners,
\emph{Krahn's proof of the Rayleigh conjecture revisited},
Arch. Math. (Basel) {\bf 96} (2011) 187--199.

\bibitem{Faber}  G. Faber, Beweis, dass unter allen homogenen membranen von gleicherfl\"{a}che und gleicher spannung die kreisf\"{o}rmige den tiefsten Grundton gibt, Sitz. bayer. Akad. Wiss. (1923), 169--172.

\bibitem{Freitas2007} P. Freitas,
\emph{Precise bounds and asymptotics for the first Dirichlet eigenvalue of triangles and rhombi},
J. Funct. Anal. {\bf 251(1)} (2007) 376--398.

\bibitem{FreitasSiudeja} P. Freitas, B. Siudeja,
\emph{Bounds for the first Dirichlet eigenvalue of triangles and quadrilaterals},
ESAIM Control Optim. Calc. Var. {\bf 16(3)} (2010) 648--676.

\bibitem{Huang} Y. Huang, Q. F. Li, S. Q. Xie, H. Yang,
\emph{A flow approach to the monotonicity of shape functionals},
preprint (2026), \href{https://arxiv.org/abs/2502.09485v7}{arXiv:2502.09485v7}.

\bibitem{Krahn}  E. Krahn, \"{U}ber eine von Rayleigh formulierte Minimaleigenschaft des Kreises, Math. Ann. 94 (1925) 97--100.

\bibitem{Krej} D. Krej\v{c}i\v{r}\'{\i}k,
\emph{Spectrum of the Laplacian in a narrow curved strip with combined Dirichlet and Neumann boundary conditions},
ESAIM Control Optim. Calc. Var. {\bf 15(3)} (2009) 555--568.

\bibitem{LaugesenSiudeja} R. S. Laugesen, B. A. Siudeja,
\emph{Triangles and other special domains}, in A. Henrot (ed.),
\emph{Shape Optimization and Spectral Theory}, De Gruyter Open (2017), 149--200.

\bibitem{Li2026} Y. T. Li,
\emph{A proof of the polygonal Faber--Krahn inequality},
preprint (2026), \href{https://arxiv.org/abs/2611.27968v1}{arXiv:2611.27968v1}.

\bibitem{Ourmieres} T. Ourmi\`eres-Bonafos,
\emph{Dirichlet eigenvalues of asymptotically flat triangles},
Asymptot. Anal. {\bf 92(3--4)} (2015) 279--312.

\bibitem{PolyaSzego} G. P\'olya, G. \Szego,
\emph{Isoperimetric Inequalities in Mathematical Physics},
Annals of Mathematics Studies, No.~27, Princeton University Press (1951).

\bibitem{Siudeja} B. Siudeja,
\emph{On mixed Dirichlet--Neumann eigenvalues of triangles},
Proc. Amer. Math. Soc. {\bf 144(6)} (2016) 2479--2493.

\bibitem{Wang2026} H. D. Wang,
\emph{The P\'olya--\Szego{} inequalities for polygons},
preprint (2026), \href{https://arxiv.org/abs/2611.22305v2}{arXiv:2611.22305v2}.

\bibitem{Zaremba} S. Zaremba,
\emph{Sur un probl\`eme toujours possible comprenant, \`a titre de cas particuliers, le probl\`eme de Dirichlet et celui de Neumann},
J. Math. Pures Appl. (9) {\bf 6} (1927) 127--163.

\end{thebibliography}
\end{document}